\documentclass[11pt,a4paper,reqno]{amsart}
\usepackage[T1]{fontenc}
\usepackage{lmodern,amssymb,booktabs}
\usepackage{enumitem}
\setlist{leftmargin=*}
\usepackage[expansion=false]{microtype}
\usepackage[textwidth=150mm,textheight=224mm,centering]{geometry}
\usepackage[hidelinks]{hyperref}
\hypersetup{pdftitle={Orthogonal arrays OA(3,6,v) exist for all odd v >= 5},
  pdfauthor={Xiao-Nan Lu},
  pdfsubject={Orthogonal arrays of strength three and index one},
  pdfkeywords={orthogonal array, difference matrix, adder, resolvable
  orthogonal array}}
\newtheorem{theorem}{Theorem}[section]
\newtheorem{lemma}[theorem]{Lemma}
\newtheorem{corollary}[theorem]{Corollary}
\newtheorem{problem}[theorem]{Problem}
\theoremstyle{definition}
\newtheorem{definition}[theorem]{Definition}
\newtheorem{construction}[theorem]{Construction}
\newtheorem{example}[theorem]{Example}

\numberwithin{equation}{section}
\makeatletter
\renewcommand{\subsection}{\@startsection{subsection}{2}{\z@}%
  {.7\linespacing\@plus\linespacing}{.5\linespacing}%
  {\normalfont\bfseries}}
\makeatother

\newcommand{\Z}{\mathbb Z}
\newcommand{\F}{\mathbb F}
\DeclareMathOperator{\OA}{OA}
\DeclareMathOperator{\AOA}{AOA}
\newcommand{\src}[2]{\underset{\scriptstyle #2}{#1}}
\newcommand{\doi}[1]{\href{https://doi.org/#1}{\nolinkurl{https://doi.org/#1}}}

\title[Orthogonal arrays $\OA(3,6,v)$ for odd $v$]
  {Orthogonal arrays $\OA(3,6,v)$ exist for all odd $v\ge5$}
\author{Xiao-Nan Lu}
\address{Department of Electrical, Electronics and Computer Engineering,
Gifu University, 1-1 Yanagido, Gifu 501-1193, Japan}
\email{lu.xiaonan.b3@f.gifu-u.ac.jp}
\thanks{This work was partly supported by JSPS KAKENHI Grant Numbers
JP22K13949 and JP24K14819.}

\begin{document}
\begin{abstract}
An orthogonal array $\OA(3,6,v)$ of strength three and index one is a
$v^3\times6$ array on $v$ symbols in which every ordered triple occurs
exactly once in any three columns. For odd $v$, the existence of an
$\OA(3,6,v)$ had remained open only for $v\equiv3,15\pmod{18}$. Ji and
Yin (2010) gave a construction of an $\OA(3,6,v)$ from a four-row
difference matrix with an adder over an abelian group of order $v$, and
conjectured that such matrices exist over $\Z_{3p}$ for all primes
$p\ge11$. We prove this conjecture in a stronger form: for every integer
$s\ge5$ coprime to $6$, we explicitly construct a four-row difference
matrix with an adder over $\Z_{3s}$. As a consequence, for odd $v>1$, an
$\OA(3,6,v)$ exists if and only if $v\ge5$, and it can then be chosen to
be resolvable.
\end{abstract}

\maketitle
\raggedbottom

\section{Introduction}

Let $V$ be a set of $v\ge2$ symbols. An \emph{orthogonal array}
$\OA(t,k,v)$ of strength $t$ and index one, where $1\le t\le k$, is a
$v^t\times k$ array
over $V$ in which every ordered $t$-tuple occurs exactly once in any
$t$ columns. An $\OA(3,6,v)$ is \emph{$1$-resolvable}, or simply
\emph{resolvable}, if its rows can be
partitioned into $v^2$ subarrays, each an $\OA(1,6,v)$, that is, each
a $v\times6$ array in which every symbol occurs once in every column.

We consider the existence of $\OA(3,6,v)$ for odd $v$.
By an asymptotic existence theorem of Moh\'acsy
\cite{Moh11}, a resolvable $\OA(3,6,v)$ exists for all
sufficiently large $v$, but this says nothing about smaller orders.
Bush's finite-field construction \cite{Bush52} gives an $\OA(3,6,q)$
for every prime power $q\ge5$. Given an $\OA(3,6,u)$ and an
$\OA(3,6,u')$, pairing their rows coordinatewise in all possible ways
gives an $\OA(3,6,uu')$, whose symbols are
the ordered pairs in the Cartesian product of the two symbol sets.
For odd $v\ge5$, taking this product over the prime powers in the
prime factorization of $v$ settles existence whenever each of these
prime powers is at least $5$. This fails exactly when $v$ is divisible by
$3$ but not by $9$, since it would then require an $\OA(3,6,3)$, which
does not exist. It remains to consider
$v\equiv3,15\pmod{18}$, that is, $v=3s$ with $s\ge5$ and
$\gcd(s,6)=1$.

Ji and Yin \cite{JY10} proposed a construction of an $\OA(3,6,v)$
from a four-row difference matrix with an adder over an abelian group
of order $v$, which we recall in Section~\ref{sec:prelim}. They gave
four-row difference matrices with adders over the additive groups of
the finite fields $\F_q$ for all prime powers $q\ge4$. They also gave such
matrices over the cyclic
groups of orders $15$ and $21$, and so obtained
an $\OA(3,6,15)$ and an $\OA(3,6,21)$. They conjectured
that a four-row difference matrix with an adder exists over the cyclic
group $\Z_{3p}$ of integers modulo $3p$ for all primes $p\ge11$.
Four-row difference matrices over these cyclic groups are known from
work of Evans \cite{E02}, but the adder is an additional condition. Li and
Cao \cite{LC26} record an $\OA(3,6,33)$ and the product families it
yields, and they obtain new families from
orthogonal large sets of disjoint incomplete Latin squares. None of these
families includes an order $v=3p$ with $p$ a prime
at least $13$.

In this paper, we prove the conjecture of Ji and Yin in a stronger
form: for every $s\ge5$ coprime to $6$, we explicitly construct a four-row
difference matrix with an adder over $\Z_{3s}$, and the proof uses
only elementary arithmetic modulo $3s$. Together with the construction
of Ji and Yin, this gives the following theorem.

\begin{theorem}\label{thm:oa}
For odd $v>1$, an $\OA(3,6,v)$ exists if and only if $v\ge5$.
Whenever such an array exists, it can be chosen to be resolvable.
\end{theorem}

\section{Preliminaries}\label{sec:prelim}

Let $G$ be an abelian group of order $v$, written additively, and let
$k\ge2$. A \emph{$(G,k,1)$-difference matrix} is a $k\times v$ matrix
$D=(d_{ij})$ over $G$, with $1\le i\le k$ and $1\le j\le v$, such
that, for any two distinct rows $h$ and $\ell$, the differences
$d_{hj}-d_{\ell j}$ list each element of $G$ once as $j$ runs from $1$ to
$v$. Adding a constant to all entries of a row,
or of a column, preserves this property.

Now let $D$ be a $(G,4,1)$-difference matrix. Subtracting the first
entry of each column from that column, we may assume that every entry
of the first row is $0$. The second row then lists $G$ once, so the
columns can be written as $(0,t,f(t),g(t))^{\top}$
with $t\in G$. The difference conditions then say precisely that $f$ and $g$ are
orthogonal orthomorphisms of $G$, that is, $f$, $g$, $t\mapsto f(t)-t$,
$t\mapsto g(t)-t$, and $g-f$ are permutations of $G$. Evans
\cite[Theorem~1]{E02} constructed such a
pair over $\Z_v$ for every odd $v>3$ with $9\nmid v$. Ge
\cite[Theorem~3.12]{Ge05} constructed such a pair for every odd $v$
divisible by $27$, and Zhang, Feng, and Wang \cite[Theorem~2]{ZFW23}
completed the cyclic case. Hence the
complete spectrum of cyclic four-row difference matrices is known: for
$v\ge2$, a $(\Z_v,4,1)$-difference matrix exists if and only if $v$ is
odd and $v\notin\{3,9\}$.

An \emph{adder} for a $(G,4,1)$-difference matrix $D=(d_{ij})$ is a
vector $\mathbf w=(w_1,\dots,w_v)$ listing each element of $G$ once, such that
the $4\times v$ matrix $D^{\mathbf w}=(d^{\mathbf w}_{ij})$ with entries
$d^{\mathbf w}_{ij}=d_{ij}$ for $i=1,2$ and $d^{\mathbf w}_{ij}=d_{ij}+w_j$
for $i=3,4$
is again a $(G,4,1)$-difference matrix. If the columns of $D$ are
$(0,t,f(t),g(t))^{\top}$ as above, write $w(t)$ for the entry of
$\mathbf w$ in the column $(0,t,f(t),g(t))^{\top}$. Then a
permutation $w$ of $G$ is an adder precisely when $f+w$ and $g+w$ are
again orthomorphisms.

Ji and Yin \cite[Theorem~3.2 and Corollary~3.3]{JY10} proposed the
following construction, stated here in an equivalent form, of an
$\OA(3,6,v)$ from a $(G,4,1)$-difference matrix with an adder. Wang, Ji, Li,
and Liang
\cite[Lemma~2.10]{WJLL18} showed that the resulting array is
resolvable for $v=15$ and $21$, and their proof applies to every odd
$v$. We include the proof for completeness.

\begin{lemma}\label{lem:array}
Let $\mathbf w=(w_1,\dots,w_v)$ be an adder for a
$(G,4,1)$-difference matrix $D=(d_{ij})$. Then the $v^3\times6$
array whose rows are
\begin{equation}\label{eq:row}
 (a-d_{1j},\,a-d_{2j},\quad b+d_{3j},\,b+d_{4j},\quad
       -a-b,\, -a-b+w_j),
\end{equation}
for $1\le j\le v$ and $a,b\in G$, is an $\OA(3,6,v)$ over $G$. If $v$
is odd, this array is resolvable.
\end{lemma}

\begin{proof}
Fix three of the six columns. Each row is given by a choice of
$(j,a,b)$, so there are $v^3$ rows. Hence it suffices to show that
the entries of a row in the three fixed columns determine $j$, $a$,
and $b$. Then distinct rows have distinct triples there, and each of
the $v^3$ ordered triples occurs exactly once. For $i=1,2,3$, call columns
$2i-1$ and $2i$ the $i$-th pair. The
second entry minus the first in these pairs is $d_{1j}-d_{2j}$,
$d_{4j}-d_{3j}$, and $w_j$, respectively, and each determines $j$.

Since there are three pairs, either the three fixed columns contain
both columns of some pair, or they contain exactly one column from
each pair.

In the first case, the two columns of that pair determine $j$. The
entries of the first, second, and third pairs are $a$, $b$, and $-a-b$
up to the known constants $d_{ij}$ and $w_j$. The third fixed column
lies in a different pair, so we obtain two of $a$, $b$, $-a-b$, and
hence both $a$ and $b$.

In the second case, the sum of the three entries is $d_{hj}-d_{\ell j}$
or $d_{hj}+w_j-d_{\ell j}$ for some $h\in\{3,4\}$ and $\ell\in\{1,2\}$,
that is, a difference of rows $h$ and $\ell$ of $D$ or of
$D^{\mathbf w}$. This determines $j$, and then the entries give $a$
and $b$.

For the resolution, fix $j$ and $c\in G$, and let the class with label
$(j,c)$ consist of the $v$ rows with $b=a-c$, $a\in G$. Their entries are
$a-d_{1j}$, $a-d_{2j}$,
$a-c+d_{3j}$, $a-c+d_{4j}$, $c-2a$, and $c-2a+w_j$. Since $v$ is odd,
$a\mapsto-2a$ is a bijection of $G$, so each column lists $G$ once.
Each row lies in exactly one class, namely the one with label
$(j,a-b)$. So the $v^2$ classes partition the array into
subarrays $\OA(1,6,v)$.
\end{proof}

We write $\F_q$ also for the additive group of the field of order $q$.
The following lemma is due to Ji and Yin, and we include its short
proof for completeness.

\begin{lemma}[{\cite[Lemma~3.4]{JY10}}]\label{lem:field}
For every prime power $q\ge4$, there is an $(\F_q,4,1)$-difference
matrix with an adder.
\end{lemma}

\begin{proof}
Take distinct
$c_1,c_2\in\F_q\setminus\{0,1,-1\}$ (in characteristic two,
$-1=1$, so this set has $q-2\ge2$ elements) and the
columns $(0,t,c_1t,c_2t)^{\top}$ with adder entries $t$, for
$t\in\F_q$. The coefficients $0,1,c_1,c_2$ are distinct, and so are
the coefficients $0,1,c_1+1,c_2+1$ in $D^{\mathbf w}$. Hence every row
difference in
either matrix is a nonzero multiple of $t$ and lists $\F_q$ once.
\end{proof}

\begin{lemma}\label{lem:product}
Let $H$ be a subgroup of an abelian group $G$. If $H$ and $G/H$
admit four-row difference matrices with adders, then so does $G$. In
particular, if $G_1$ and $G_2$ admit four-row difference matrices with
adders, then so does $G_1\times G_2$.
\end{lemma}

\begin{proof}
Write each column of the matrix over $G/H$, followed by its adder
entry, as a vector in $(G/H)^5$, and choose a vector in $G^5$ that maps
to it. Add to this vector each of the $|H|$ such vectors in $H^5$ from
the matrix over $H$. This gives $|G|$ vectors in $G^5$, whose first
four entries form a column and whose last entry is its adder entry.
Each row difference, in the new matrix and in its modification by the
new adder, and the adder entry itself is an integer combination of these
five entries. For a fixed vector chosen over $G/H$, the values of such a
combination at the $|H|$ new vectors run once through one coset of $H$,
and these cosets run once through $G/H$. So each combination lists $G$ once.
For the last
statement, take $G=G_1\times G_2$ and $H=G_2$.
\end{proof}

\section{Proof of Theorem~\ref{thm:oa}}\label{sec:proof}

By Lemmas~\ref{lem:array}, \ref{lem:field}, and~\ref{lem:product},
Theorem~\ref{thm:oa}
reduces to the following theorem, which proves the conjecture of Ji
and Yin \cite[p.~246]{JY10} in a stronger form.

\begin{theorem}\label{thm:dm}
For every integer $s\ge5$ coprime to $6$, there exists a
$(\Z_{3s},4,1)$-difference matrix with an adder.
\end{theorem}

\begin{proof}[Proof of Theorem~\ref{thm:oa}, assuming Theorem~\ref{thm:dm}]
Let $v\ge5$ be odd. If $3\mid v$ and $9\nmid v$, then $v=3s$ with
$s\ge5$ and $\gcd(s,6)=1$, and Theorem~\ref{thm:dm} gives a
$(\Z_v,4,1)$-difference matrix with an adder. Otherwise, each prime
power in the prime factorization of $v$ is at least $5$, and
Lemmas~\ref{lem:field} and~\ref{lem:product}
give a difference matrix with an adder over the product of the
corresponding fields. In either case, Lemma~\ref{lem:array} yields a
resolvable $\OA(3,6,v)$.

An $\OA(3,6,3)$ would give an $\OA(2,5,3)$ by retaining the rows
with a prescribed first entry and deleting that column. Fix one of
the nine rows of the latter array. In each column two other rows
agree with it, and no other row agrees with it in two columns.
This requires ten other rows, whereas there are only eight.
\end{proof}

The rest of this section proves Theorem~\ref{thm:dm}.

\subsection{Difference matrices with adders as admissible sets of
quadruples}\label{sec:coordinates}
In this subsection, $G$ is an abelian group of odd order $v$. Then
$y\mapsto y+y$ is a bijection of $G$, and we write $y\mapsto\tfrac12y$
for its inverse.

Let $D$ be a $(G,4,1)$-difference matrix with an adder $\mathbf w$.
Adding a constant to all entries of a column changes no difference.
Adding $-\tfrac12(d_1+d_2)$ to every entry of a column
$(d_1,d_2,d_3,d_4)^{\top}$, and leaving its adder entry unchanged, we may
assume that the first two entries of every column are
opposite. Such a column $(d_1,d_2,d_3,d_4)^{\top}$, together with
its adder entry $e$ (the corresponding entry of $\mathbf w$), is
determined by the four elements
\[
 x_0=\tfrac12(d_1-d_2),\qquad x_1=\tfrac12(d_4-d_3),\qquad
 x_2=\tfrac12e,\qquad z=\tfrac12(d_3+d_4+e),
\]
since then
\begin{equation}\label{eq:column}
 (d_1,d_2,d_3,d_4)=\bigl(x_0,\ -x_0,\ z-x_2-x_1,\ z-x_2+x_1\bigr),
 \qquad e=2x_2.
\end{equation}
We call $(x_0,x_1,x_2;z)$ the \emph{quadruple} of the column
$(d_1,d_2,d_3,d_4)^{\top}$, together with its adder entry $e$.

To see why these coordinates are natural, substitute
\eqref{eq:column} and $w_j=e=2x_2$ into the row \eqref{eq:row} of
Lemma~\ref{lem:array}. The three pairs of entries of the row become
\[
 \begin{array}{l@{\qquad}l}
 a-x_0, & a+x_0,\\
 (b+z-x_2)-x_1, & (b+z-x_2)+x_1,\\
 (-a-b+x_2)-x_2, & (-a-b+x_2)+x_2.
 \end{array}
\]
The two entries of each pair are symmetric about $a$,
$b+z-x_2$, and $-a-b+x_2$, respectively, and these three centers sum
to $z$. So the differences of the two entries in the three pairs
are $\pm2x_0$, $\pm2x_1$, and $\pm2x_2$, and the sum of one entry from each
pair is
$z\pm x_0\pm x_1\pm x_2$. In these coordinates, the three pairs of
columns of the array play the same role.
Lemma~\ref{lem:dictionary} below translates the conditions on $D$
and $\mathbf w$ into the following conditions on the quadruples. In
this form, the difference between rows $1$ and $2$, the difference between
rows $3$ and $4$, and the adder correspond to $x_0$, $x_1$, and $x_2$,
and play symmetric roles. This symmetry is the key to our construction.

\begin{definition}\label{def:admissible}
Let $\mathcal{L}$ be a set of $v$ quadruples over $G$. An expression in
$x_0,x_1,x_2,z$, such as $z-x_0+x_1+x_2$, \emph{takes each value once
on $\mathcal{L}$} if its values at the quadruples
$(x_0,x_1,x_2;z)\in\mathcal{L}$ are the $v$ elements of $G$, each
exactly once. The set $\mathcal{L}$ is \emph{admissible} if each of the
eleven expressions
\begin{equation}\label{eq:forms}
 x_0,\qquad x_1,\qquad x_2,\qquad z\pm x_0\pm x_1\pm x_2,
\end{equation}
with the three signs chosen independently, takes each value once on
$\mathcal{L}$.
\end{definition}

\begin{lemma}\label{lem:dictionary}
Let $\mathcal{L}$ be a set of $v$ quadruples over $G$. The columns
$(d_1,d_2,d_3,d_4)^{\top}$ given by
\eqref{eq:column}, for the quadruples in $\mathcal{L}$, form a
$(G,4,1)$-difference matrix with an adder whose entries are $e=2x_2$
if and only if $\mathcal{L}$ is admissible. Moreover, every
$(G,4,1)$-difference matrix with
an adder arises in this way after a constant is added to each column.
\end{lemma}

\begin{proof}
A $(G,4,1)$-difference matrix $D$ with an adder $\mathbf w$ is subject
to eleven conditions: each of the six row differences of $D$, each of
the four differences between a row in $\{1,2\}$ and a row in
$\{3,4\}$ in $D^{\mathbf w}$, and $\mathbf w$ itself must list $G$
once. The differences between rows $1$ and $2$ and between rows
$3$ and $4$ are the
same in $D$ and $D^{\mathbf w}$.

By \eqref{eq:column}, the difference of rows $1$ and $2$ is
$d_1-d_2=2x_0$, and that of rows $4$ and $3$ is $d_4-d_3=2x_1$. For
$h\in\{3,4\}$ and $\ell\in\{1,2\}$, the difference of rows $h$ and $\ell$ is
$d_h-d_\ell=z-x_2\pm x_1\pm x_0$ in $D$ and
$d_h+e-d_\ell=z+x_2\pm x_1\pm x_0$ in $D^{\mathbf w}$. Here the sign of
$x_1$ is $-$ for $h=3$ and $+$ for $h=4$, and the sign of $x_0$ is $-$
for $\ell=1$ and $+$ for $\ell=2$. For instance, $d_3-d_1=z-x_2-x_1-x_0$.
Since the adder entry is $e=2x_2$, the eleven conditions say that
$2x_0$, $2x_1$, $2x_2$, and $z\pm x_0\pm x_1\pm x_2$ take each value once
on $\mathcal{L}$. Since $y\mapsto y+y$ is a bijection of $G$,
these are the conditions of Definition~\ref{def:admissible}.

For the last statement, translate each column so that its first two
entries are opposite, and use \eqref{eq:column}. Since
$2x_0=d_1-d_2$ takes distinct values on distinct columns, the $v$
columns give $v$ distinct quadruples.
\end{proof}

\subsection{The construction and proof of
Theorem~\ref{thm:dm}}\label{sec:construction}

We fix an integer $s\ge5$ coprime to $6$ and write $s=2m+1$, so that
$3s=6m+3$. By Lemma~\ref{lem:dictionary}, to prove
Theorem~\ref{thm:dm} it suffices to construct an admissible set of
$3s$ quadruples over $\Z_{3s}$.

For a quadruple $Q=(x_0,x_1,x_2;z)$ over $\Z_{3s}$, put
\[
 \rho Q=(x_1,x_2,x_0;\,z+s),\qquad \sigma Q=(-x_0,-x_2,-x_1;\,-z).
\]
These are permutations of the quadruples over $\Z_{3s}$, of order $3$
and $2$, respectively, and $\sigma\rho=\rho^{-1}\sigma$, as for a
rotation and a reflection. Explicitly, if $Q=(x_0,x_1,x_2;z)$, then
\begin{equation}\label{eq:rotate}
 \rho^iQ=(x_i,\ x_{i+1},\ x_{i+2};\ z+is)\qquad\text{for }i=0,1,2,
\end{equation}
with subscripts modulo $3$. The map $\rho$ moves the first three
entries cyclically. The translation by $s$ makes the fourth entries of
$Q$, $\rho Q$, and $\rho^2Q$ the three elements $z$, $z+s$, and $z+2s$
of $\Z_{3s}$ that are congruent to $z$ modulo $s$. For a set $\mathcal{X}$
of quadruples, we
write $\langle\sigma\rangle\mathcal{X}=\mathcal{X}\cup\sigma\mathcal{X}$
and $\langle\rho\rangle\mathcal{X}=\mathcal{X}\cup\rho\mathcal{X}\cup
\rho^2\mathcal{X}$.

\begin{construction}\label{con:dm}
If $s\equiv1\pmod6$, let
\begin{align*}
 B_j&=(j,\ j+m,\ j+2m;\ sj)\qquad\text{for }2\le j\le m,\\
 E&=(1,\ -3m-1,\ -2m-1;\ 2m+1),\\
 C&=(0,\ m+1,\ -m-1;\ 0).
\end{align*}
If $s\equiv5\pmod6$, let
\begin{align*}
 B_j&=(j,\ j-2m-2,\ j+2m+2;\ -sj)\qquad\text{for }1\le j\le m-2,\\
 E&=(-m-3,\ m,\ -m-2;\ 0),\\
 F&=(-3m-1,\ 1-m,\ -m-1;\ 2m+1),\\
 C&=(0,\ -2m-2,\ 2m+2;\ 0).
\end{align*}
Let $\mathcal{P}$ be the set of quadruples in the applicable case,
where the $B_j$ are omitted if their range of $j$ is empty, and put
$\mathcal{S}=\langle\sigma\rangle\mathcal{P}$ and
$\mathcal{L}=\langle\rho\rangle\mathcal{S}$. Let $D$ be the matrix whose
columns are given by \eqref{eq:column} for the
quadruples in $\mathcal{L}$, and let $\mathbf w$ be the vector of the
corresponding adder entries $e=2x_2$.
\end{construction}

\begin{example}[$v=21$]\label{ex:21}
Let $s=7$, and hence $m=3$. Then $\mathcal{P}$ consists of
\[
 B_2=(2,5,8;\,-7),\qquad B_3=(3,6,9;\,0),\qquad
 E=(1,-10,-7;\,7),\qquad C=(0,4,-4;\,0).
\]
The construction gives the following $(\Z_{21},4,1)$-difference
matrix $D$ and adder $\mathbf w$.
{\setlength{\arraycolsep}{2.4pt}
\[
\left(\begin{array}{*{21}{r}}
2 & 5 & 8 & 19 & 13 & 16 & 3 & 6 & 9 & 18 & 12 & 15 & 1 & 11 & 14 & 20 & 7 & 10 & 0 & 4 & 17 \\
19 & 16 & 13 & 2 & 8 & 5 & 18 & 15 & 12 & 3 & 9 & 6 & 20 & 10 & 7 & 1 & 14 & 11 & 0 & 17 & 4 \\
1 & 11 & 0 & 20 & 0 & 10 & 6 & 16 & 5 & 15 & 16 & 5 & 3 & 20 & 9 & 18 & 12 & 1 & 0 & 11 & 10 \\
11 & 6 & 4 & 4 & 11 & 6 & 18 & 13 & 11 & 18 & 4 & 20 & 4 & 6 & 11 & 11 & 11 & 20 & 8 & 3 & 10 \\
\hline
16 & 4 & 10 & 11 & 17 & 5 & 18 & 6 & 12 & 9 & 15 & 3 & 7 & 2 & 1 & 20 & 19 & 14 & 13 & 0 & 8
\end{array}\right)
\]}
The first four rows form $D$, the
row below the rule is $\mathbf w$, and entries are written in $[0,20]$.
The columns come
in seven consecutive groups of three, from $S$, $\rho S$, and
$\rho^2S$ for $S=B_2,\sigma B_2,B_3,\sigma B_3,E,\sigma E,C$ in
turn. For instance, $B_2$
gives the first column $(2,19,1,11)^{\top}$, with adder entry $16$.
\end{example}

When $s=5$, there is no $B_j$. In both cases of
Construction~\ref{con:dm}, $\mathcal{P}$ has $m+1$
quadruples, and $\sigma C=C$. So $\mathcal{S}$ has at most $2m+1=s$
quadruples, and $\mathcal{L}$ has at most $3s$. By
Lemma~\ref{lem:dictionary}, it remains to show that $\mathcal{L}$ has
exactly $3s$ quadruples and is admissible. Then $D$ is a
$(\Z_{3s},4,1)$-difference matrix with adder $\mathbf w$. Let
\[
 \mathcal{H}=\{\rho C\}\cup\{\rho^iP:\ P\in\mathcal{P}\setminus\{C\},\
 i=0,1,2\}.
\]
Since $\sigma\rho^i=\rho^{-i}\sigma$ and $\sigma C=C$, the map $\sigma$
sends $\rho^iP$ to $\rho^{-i}\sigma P$ and $\rho C$ to $\rho^2C$. Hence
$\mathcal{L}=\{C\}\cup\mathcal{H}\cup\sigma\mathcal{H}$.
We first
verify four properties of the quadruples of Construction~\ref{con:dm},
concerning the expressions $x_0$, $x_0+x_1+x_2$, $z-x_0+x_1+x_2$, and
$z+x_0-x_1-x_2$ (Lemmas~\ref{lem:x}--\ref{lem:plus}). We then deduce
admissibility from the symmetries $\rho$ and $\sigma$.

For integers $a,b$, we write $[a,b]=\{a,a+1,\dots,b\}$, which is
$\emptyset$ if $a>b$. We represent each element of $\Z_{3s}$ by an
integer in $[-3m-1,\,3m+1]$, each residue modulo $s$ by an integer in
$[-m,m]$, and each residue modulo $3$ by $-1$, $0$, or $1$, and we write
$|y|$ for the absolute value of the representative of $y$. When $s=5$,
the pieces labeled by $B_j$ in the partitions below are empty.

\begin{lemma}\label{lem:x}
We have
\[
 \{\pm x_0:\ (x_0,x_1,x_2;z)\in\mathcal{H}\}=\Z_{3s}\setminus\{0\}.
\]
\end{lemma}

\begin{proof}
By \eqref{eq:rotate}, if $P=(x_0,x_1,x_2;z)$, then the first entries
of $P$, $\rho P$, and $\rho^2P$ are $x_0$, $x_1$, and $x_2$. So the first
entries of the quadruples in $\mathcal{H}$ are the first three entries
of the quadruples in $\mathcal{P}\setminus\{C\}$, together with the
second entry of $C$, and it suffices that their absolute values form
the set $[1,3m+1]$. By Construction~\ref{con:dm}, they give the
following partitions. The label under each piece names the quadruples
of $\mathcal{H}$ whose first entries have the absolute values in
the piece. For example, the
piece $[m+2,2m]$ in the first partition consists of the first entries
of $\rho B_j=(j+m,\,j+2m,\,j;\,sj+s)$, $2\le j\le m$. If $s\equiv1\pmod6$,
we have
\begin{align*}
 [1,3m+1]&=\src{\{1\}}{E}\cup\src{[2,m]}{B_j}\cup\src{\{m+1\}}{\rho C}
   \cup\src{[m+2,2m]}{\rho B_j}\\
   &\qquad\cup\src{\{2m+1\}}{\rho^2E}\cup\src{[2m+2,3m]}{\rho^2B_j}
   \cup\src{\{3m+1\}}{\rho E},
\end{align*}
and if $s\equiv5\pmod6$, we have
\begin{align*}
 [1,3m+1]&=\src{[1,m-2]}{B_j}\cup\src{\{m-1\}}{\rho F}\cup\src{\{m\}}{\rho E}
   \cup\src{\{m+1\}}{\rho^2F}\cup\src{\{m+2\}}{\rho^2E}\\
   &\qquad\cup\src{\{m+3\}}{E}\cup\src{[m+4,2m+1]}{\rho B_j}
   \cup\src{\{2m+2\}}{\rho C}\cup\src{[2m+3,3m]}{\rho^2B_j}
   \cup\src{\{3m+1\}}{F}.
\end{align*}
\end{proof}

\begin{lemma}\label{lem:sum}
Reducing modulo $s$, we have
\[
 \{\pm(x_0+x_1+x_2):\
 (x_0,x_1,x_2;z)\in\mathcal{P}\setminus\{C\}\}=\Z_s\setminus\{0\}.
\]
\end{lemma}

\begin{proof}
Let $3^{-1}$ be the inverse of $3$ modulo $s$. Since $3$ is a unit modulo
$s$, it suffices that the absolute values of the residues of
$3^{-1}(x_0+x_1+x_2)$ modulo $s$, for
$(x_0,x_1,x_2;z)\in\mathcal{P}\setminus\{C\}$, form the set $[1,m]$. If
$s\equiv1\pmod6$, the sums are $3(j+m)$ for $B_j$ and
$-5m-1=3(-m)-s$ for $E$. Since $m\equiv-m-1\pmod s$, the residues are
$[1-m,-1]$ from the $B_j$ and $-m$ from $E$. If $s\equiv5\pmod6$, the
sums are $3j$ for $B_j$, $-m-5=3(m-1)-2s$ for $E$, and
$-5m-1=3(-m)-s$ for $F$. So the residues are $[1,m-2]$ from the $B_j$,
$m-1$ from $E$, and $-m$ from $F$.
\end{proof}

Lemma~\ref{lem:minus} below uses a unit $\lambda$ of $\Z_{3s}$ that
preserves residues modulo $s$ and negates residues modulo $3$. In
Table~\ref{tab:minus}, multiplication by $\lambda$ makes the
coefficient of $j$ equal to $1$. Let
\[
 \lambda=\begin{cases}
 1+s&\text{if }s\equiv1\ (\mathrm{mod}\ 6),\\
 1-s&\text{if }s\equiv5\ (\mathrm{mod}\ 6).
 \end{cases}
\]
Then
$\lambda\equiv1\pmod s$ and $\lambda\equiv-1\pmod3$, so $\lambda^2=1$ in
$\Z_{3s}$.

\begin{lemma}\label{lem:minus}
We have
\[
 \{\pm\lambda(z-x_0+x_1+x_2):\
 (x_0,x_1,x_2;z)\in\mathcal{H}\}=\Z_{3s}\setminus\{0\}.
\]
\end{lemma}

\begin{proof}
For each $H=(x_0,x_1,x_2;z)$ in $\mathcal{H}$, Table~\ref{tab:minus}
lists $z-x_0+x_1+x_2$, its product with $\lambda$, and the absolute value
of this product. In the rows for
$B_j$, $\rho B_j$, and $\rho^2B_j$, the last column lists these absolute
values for all $j$. As in the proof of Lemma~\ref{lem:x}, it
suffices that these absolute values form the set $[1,3m+1]$. The entries
of $H$ are given by Construction~\ref{con:dm} and \eqref{eq:rotate}.
Moreover, the product $sy$ in
$\Z_{3s}$ is $s$ times the residue of $y$ modulo $3$. So $\lambda y=y+sy$
if $s\equiv1\pmod6$ and $\lambda y=y-sy$ if $s\equiv5\pmod6$.
Here $m=(s-1)/2$ is congruent to $0$ modulo $3$ if $s\equiv1\pmod6$, and
to $2$ if $s\equiv5\pmod6$. For example, if $s\equiv1\pmod6$, then
$\rho B_j=(j+m,\,j+2m,\,j;\,sj+s)$, so
$z-x_0+x_1+x_2=(sj+s)-(j+m)+(j+2m)+j=\lambda j+3m+1$. Since
$3m+1\equiv1\pmod3$ and $\lambda^2=1$, we get
$\lambda(\lambda j+3m+1)=j+(3m+1)+s=j+5m+2$, which is $j-m-1$ in $\Z_{3s}$.
The last column of
Table~\ref{tab:minus} gives the following partitions, where the label
under each piece names the quadruples of $\mathcal{H}$ at which these
values occur. If $s\equiv1\pmod6$, we have
\begin{align*}
 [1,3m+1]&=\src{[1,m-1]}{\rho B_j}\cup\src{\{m\}}{\rho E}\cup\src{\{m+1\}}{E}
   \cup\src{\{m+2\}}{\rho^2E}\\
   &\qquad\cup\src{[m+3,2m+1]}{\rho^2B_j}\cup\src{\{2m+2\}}{\rho C}
   \cup\src{[2m+3,3m+1]}{B_j},
\end{align*}
and if $s\equiv5\pmod6$, we have
\begin{align*}
 [1,3m+1]&=\src{[1,m-2]}{B_j}\cup\src{\{m-1\}}{\rho^2E}\cup\src{\{m\}}{F}
   \cup\src{\{m+1\}}{E}\cup\src{\{m+2\}}{\rho F}\\
   &\qquad\cup\src{\{m+3\}}{\rho^2F}\cup\src{\{m+4\}}{\rho E}
   \cup\src{[m+5,2m+2]}{\rho^2B_j}\cup\src{\{2m+3\}}{\rho C}
   \cup\src{[2m+4,3m+1]}{\rho B_j}.
\end{align*}
\end{proof}

\begin{table}[t]
\renewcommand{\arraystretch}{1.12}
\caption{Values for checking the proof of
Lemma~\ref{lem:minus}.}\label{tab:minus}
\centering\small
\begin{tabular}{@{}llll@{}}
\toprule
$H$ & $z-x_0+x_1+x_2$ & $\lambda(z-x_0+x_1+x_2)$ & absolute value\\
\midrule
\multicolumn{4}{@{}l}{$s\equiv1\pmod 6$, \ $2\le j\le m$}\\
$B_j$       & $\lambda j+3m$   & $j-3m-3$ & $[2m+3,3m+1]$\\
$\rho B_j$  & $\lambda j+3m+1$ & $j-m-1$  & $[1,m-1]$\\
$\rho^2B_j$ & $\lambda j+3m+2$ & $j+m+1$  & $[m+3,2m+1]$\\
$E$         & $3m+1$  & $-m-1$  & $m+1$\\
$\rho E$    & $-m$    & $-m$    & $m$\\
$\rho^2E$   & $1-m$   & $m+2$   & $m+2$\\
$\rho C$    & $-1$    & $-2m-2$ & $2m+2$\\
\midrule
\multicolumn{4}{@{}l}{$s\equiv5\pmod 6$, \ $1\le j\le m-2$}\\
$B_j$       & $\lambda j$   & $j$      & $[1,m-2]$\\
$\rho B_j$  & $\lambda j+2$ & $j+2m+3$ & $[2m+4,3m+1]$\\
$\rho^2B_j$ & $\lambda j-2$ & $j-2m-3$ & $[m+5,2m+2]$\\
$E$         & $m+1$   & $m+1$   & $m+1$\\
$\rho E$    & $-m-4$  & $-m-4$  & $m+4$\\
$\rho^2E$   & $-m-2$  & $m-1$   & $m-1$\\
$F$         & $-3m-1$ & $-m$    & $m$\\
$\rho F$    & $m-1$   & $-m-2$  & $m+2$\\
$\rho^2F$   & $1-3m$  & $m+3$   & $m+3$\\
$\rho C$    & $2$     & $2m+3$  & $2m+3$\\
\bottomrule
\end{tabular}
\end{table}

\begin{table}[t]
\renewcommand{\arraystretch}{1.12}
\caption{Values for checking the proof of Lemma~\ref{lem:plus}.}\label{tab:plus}
\centering\small
\begin{tabular}{@{}lllll@{}}
\toprule
$H$ & $n(H)$ & residue modulo $3$ & $r(H)$ & set of values\\
\midrule
\multicolumn{5}{@{}l}{$s\equiv1\pmod 6$, \ $2\le j\le m$}\\
$B_j$       & $2mj-3m$   & $0$  & $m+2-j$ & $[2,m]$\\
$\rho B_j$  & $2mj+m+1$  & $1$  & $m+1-j$ & $[1,m-1]$\\
$\rho^2B_j$ & $2mj+5m+2$ & $-1$ & $j-m$   & $[2-m,0]$\\
$E$         & $m+1$   & $1$  & $-m$  & \\
$\rho E$    & $3m+1$  & $1$  & $m$   & \\
$\rho^2E$   & $m-1$   & $-1$ & $1-m$ & \\
$\rho C$    & $-2m$   & $0$  & $1$   & \\
\midrule
\multicolumn{5}{@{}l}{$s\equiv5\pmod 6$, \ $1\le j\le m-2$}\\
$B_j$       & $-(2m+2)j$      & $0$  & $j$   & $[1,m-2]$\\
$\rho B_j$  & $-(2m+2)j-2m-3$ & $-1$ & $j+2$ & $[3,m]$\\
$\rho^2B_j$ & $-(2m+2)j+8m+6$ & $1$  & $2-j$ & $[4-m,1]$\\
$E$         & $-m-1$  & $0$  & $m$   & \\
$\rho E$    & $3-m$   & $1$  & $3-m$ & \\
$\rho^2E$   & $-3m$   & $0$  & $m-1$ & \\
$F$         & $m$     & $-1$ & $-m$  & \\
$\rho F$    & $m+2$   & $1$  & $1-m$ & \\
$\rho^2F$   & $3m-1$  & $-1$ & $2-m$ & \\
$\rho C$    & $-2m-3$ & $-1$ & $2$   & \\
\bottomrule
\end{tabular}
\end{table}

\begin{lemma}\label{lem:plus}
We have
\[
 \{\pm(z+x_0-x_1-x_2):\ (x_0,x_1,x_2;z)\in\mathcal{H}\}=\Z_{3s}\setminus\{0\}.
\]
\end{lemma}

\begin{proof}
By the Chinese remainder theorem, an element of $\Z_{3s}$ is determined
by its residues modulo $s$ and modulo $3$. For
$H=(x_0,x_1,x_2;z)\in\mathcal{H}$, let
$n(H)=z+x_0-x_1-x_2$. If $n(H)\equiv0\pmod3$, let $r(H)$ be the
absolute value of the residue of $n(H)$ modulo $s$. Otherwise, let $r(H)$ be
the residue modulo $s$ of whichever of $n(H)$
and $-n(H)$ is congruent to $1$ modulo $3$. Suppose that the $r(H)$ with
$n(H)\equiv0\pmod3$ form
the set $[1,m]$, and the $r(H)$ with $n(H)\not\equiv0\pmod3$ form the set
$[-m,m]$. Then the numbers $\pm n(H)$ divisible by $3$ are exactly the
nonzero elements of $\Z_{3s}$ divisible by $3$, and those congruent to
$1$ modulo $3$ are exactly the elements of $\Z_{3s}$ congruent to $1$
modulo $3$. By negation, the same holds for $-1$, and the lemma
follows.

Table~\ref{tab:plus} lists $n(H)$, its residue modulo $3$, and $r(H)$.
In the rows for $B_j$, $\rho B_j$, and $\rho^2B_j$, the last column lists
the values of $r(H)$ for all $j$. For example, if
$s\equiv1\pmod6$, then $B_j=(j,\,j+m,\,j+2m;\,sj)$, so
$n(B_j)=sj+j-(j+m)-(j+2m)=2mj-3m$. Since $m\equiv0\pmod3$ and
$2m\equiv-1\pmod s$, we get $n(B_j)\equiv0\pmod3$ and
$n(B_j)\equiv-j-3m\equiv m+2-j\pmod s$, so $r(B_j)=m+2-j$. The $r(H)$ with
$n(H)\equiv0\pmod3$ give the following partitions, labeled as in the
proof of Lemma~\ref{lem:minus}. If $s\equiv1\pmod6$, we have
\begin{align*}
 [1,m]&=\src{\{1\}}{\rho C}\cup\src{[2,m]}{B_j},
\end{align*}
and if $s\equiv5\pmod6$, we have
\begin{align*}
 [1,m]&=\src{[1,m-2]}{B_j}\cup\src{\{m-1\}}{\rho^2E}\cup\src{\{m\}}{E}.
\end{align*}
The other $r(H)$ give the following partitions. If $s\equiv1\pmod6$, we have
\begin{align*}
 [-m,m]&=\src{\{-m\}}{E}\cup\src{\{1-m\}}{\rho^2E}\cup\src{[2-m,0]}{\rho^2B_j}
   \cup\src{[1,m-1]}{\rho B_j}\cup\src{\{m\}}{\rho E},
\end{align*}
and if $s\equiv5\pmod6$, we have
\begin{align*}
 [-m,m]&=\src{\{-m\}}{F}\cup\src{\{1-m\}}{\rho F}\cup\src{\{2-m\}}{\rho^2F}
   \cup\src{\{3-m\}}{\rho E}\\
   &\qquad\cup\src{[4-m,1]}{\rho^2B_j}\cup\src{\{2\}}{\rho C}
   \cup\src{[3,m]}{\rho B_j}.
\end{align*}
\end{proof}

Using $\rho$ and $\sigma$, we now extend Lemmas~\ref{lem:x}--\ref{lem:plus}
from $\mathcal{H}$ and $\mathcal{P}$ to all of $\mathcal{L}$.

\begin{proof}[Proof of Theorem~\ref{thm:dm}]
By Lemma~\ref{lem:dictionary}, it suffices to show that $\mathcal{L}$
has $3s$ quadruples and that each of the eleven expressions
\eqref{eq:forms} takes each value once on $\mathcal{L}$. Since
$\mathcal{L}$ has at most $3s$ quadruples, it suffices that the values
on $\mathcal{L}$ of each of the eleven expressions include every element
of $\Z_{3s}$.

Since $\mathcal{L}=\langle\rho\rangle\langle\sigma\rangle\mathcal{P}$ and
$\sigma\rho=\rho^{-1}\sigma$, the maps $\rho$ and $\sigma$ permute
$\mathcal{L}$. Recall that
$\mathcal{L}=\{C\}\cup\mathcal{H}\cup\sigma\mathcal{H}$. For a quadruple
$Q=(x_0,x_1,x_2;z)$, we have
\[
 \sigma Q=(-x_0,-x_2,-x_1;\,-z),\qquad
 \rho Q=(x_1,x_2,x_0;\,z+s),\qquad
 \rho^2Q=(x_2,x_0,x_1;\,z+2s).
\]
Substituting these entries for $x_0,x_1,x_2,z$ gives the values of some
of the expressions \eqref{eq:forms} at $\sigma Q$, $\rho Q$, and
$\rho^2Q$ in the following table. Its first row lists the expressions,
which are their values at $Q$. For example, the value of
$z-x_0+x_1+x_2$ at $\rho Q$ is $(z+s)-x_1+x_2+x_0$.
\begin{center}
\renewcommand{\arraystretch}{1.12}
\small
\begin{tabular}{@{}lllll@{}}
\toprule
$Q$ & $x_0$ & $z-x_0+x_1+x_2$ & $z+x_0-x_1-x_2$ & $z\pm(x_0+x_1+x_2)$\\
\midrule
$\sigma Q$ & $-x_0$ & $-(z-x_0+x_1+x_2)$ & $-(z+x_0-x_1-x_2)$ & $-(z\pm(x_0+x_1+x_2))$\\
$\rho Q$ & $x_1$ & $z+x_0-x_1+x_2+s$ & $z-x_0+x_1-x_2+s$ & $z\pm(x_0+x_1+x_2)+s$\\
$\rho^2Q$ & $x_2$ & $z+x_0+x_1-x_2+2s$ & $z-x_0-x_1+x_2+2s$ & $z\pm(x_0+x_1+x_2)+2s$\\
\bottomrule
\end{tabular}
\end{center}
We treat the eleven expressions in three steps. Step~(1) treats $x_0$,
$z-x_0+x_1+x_2$, and $z+x_0-x_1-x_2$. Step~(2) uses $\rho$ to deduce the
result for $x_1$, $x_2$, and the other four expressions
$z\pm x_0\pm x_1\pm x_2$ whose signs are not all equal. Step~(3) treats
$z+x_0+x_1+x_2$ and $z-x_0-x_1-x_2$.
\begin{enumerate}
\item By the row for $\sigma Q$, the value of each expression in the
table at $\sigma Q$ is minus its value at $Q$. Each of them is $0$ at
$C$, since $C$ is of the form $(0,y,-y;0)$. Since
$\mathcal{L}=\{C\}\cup\mathcal{H}\cup\sigma\mathcal{H}$, the values on
$\mathcal{L}$ of each of the first three expressions are $0$ and its
values on $\mathcal{H}$ together with their negatives. These include
every element of $\Z_{3s}$ by Lemma~\ref{lem:x}, by
Lemma~\ref{lem:minus} and $\lambda^2=1$, and by Lemma~\ref{lem:plus},
respectively.
\item Since $\rho$ permutes $\mathcal{L}$, by~(1) the values of each of the
first three expressions at the quadruples $\rho Q$ and $\rho^2Q$,
$Q\in\mathcal{L}$, include every element of $\Z_{3s}$. By the rows
for $\rho Q$ and $\rho^2Q$, so do the values on $\mathcal{L}$ of $x_1$,
$x_2$, $z+x_0-x_1+x_2$, $z+x_0+x_1-x_2$, $z-x_0+x_1-x_2$, and
$z-x_0-x_1+x_2$, since adding $s$ or $2s$ does not affect this.
\item Every quadruple in $\mathcal{S}=\langle\sigma\rangle\mathcal{P}$ has
$z\equiv0\pmod s$. Since $\mathcal{S}=\mathcal{P}\cup\sigma\mathcal{P}$,
$\sigma C=C$, and the value of $x_0+x_1+x_2$ at $\sigma P$ is minus
its value at $P$, for each fixed sign the values
of $z\pm(x_0+x_1+x_2)$ on $\mathcal{S}$ are congruent modulo $s$ to $0$
and to the numbers $\pm(x_0+x_1+x_2)$ for
$(x_0,x_1,x_2;z)\in\mathcal{P}\setminus\{C\}$. By Lemma~\ref{lem:sum},
they represent every residue modulo $s$. By the rows for $\rho Q$ and
$\rho^2Q$, the values at $\rho Q$ and $\rho^2Q$ are the value at $Q$ plus
$s$ and $2s$. Since $\mathcal{L}=\langle\rho\rangle\mathcal{S}$, the
values of $z\pm(x_0+x_1+x_2)$ on $\mathcal{L}$ include every element of
$\Z_{3s}$.\qedhere
\end{enumerate}
\end{proof}

\section{Further remarks}\label{sec:remarks}

We derive some consequences of Theorems~\ref{thm:oa} and~\ref{thm:dm},
and end with the cases that remain open. We begin with
augmented orthogonal arrays. An \emph{augmented orthogonal
array} $\AOA(1,3,6,v)$ is a $v^3\times7$ array whose first six columns
form an $\OA(3,6,v)$ and whose seventh column is over a set of $v^2$
symbols, such that the seventh column and any one of the first six
contain each ordered pair exactly once. Wang et al.\
\cite[Theorem~1.3]{WJLL18} showed that an
$\AOA(1,3,6,v)$ exists if and only if a resolvable $\OA(3,6,v)$ exists.
For odd $v$, they proved existence when $\gcd(v,18)\ne3$
\cite[Theorem~2.9]{WJLL18} and when $v$ is $15$ or $21$
\cite[Lemma~2.10]{WJLL18}. The
resolution in Theorem~\ref{thm:oa} supplies all remaining odd orders
$v\ge5$.

\begin{corollary}
\emergencystretch=2em
For every odd $v\ge5$, there exists an augmented orthogonal array
$\AOA(1,3,6,v)$.
\end{corollary}

\begin{proof}
Append to each row of the array in Theorem~\ref{thm:oa} the label
of its resolution class. Within each class, every symbol occurs once
in each of the six columns. So, for each of the first six columns,
the ordered pair formed by the entry in that column and the class
label occurs in exactly one row, as required.
\end{proof}

We next turn to difference matrices with adders.
Using Theorem~\ref{thm:dm}, we determine the orders $v$ for which a
four-row difference matrix with an adder exists over some abelian group
of order $v$, and, when $9\nmid v$, over the cyclic group $\Z_v$. We
first prove two necessary conditions.

\begin{lemma}\label{lem:necessary}
Let $G$ be an abelian group of order $v\ge2$. If a $(G,4,1)$-difference
matrix exists, then $v\ge4$. If $G$ has a unique element of order $2$,
then no $(G,4,1)$-difference matrix exists.
\end{lemma}

\begin{proof}
Let $D$ be a $(G,4,1)$-difference matrix. Subtracting from each row its
first entry makes the first column of $D$ zero, so every other column
has four distinct entries, and $v\ge4$. Suppose now that $G$ has a
unique element $u$ of order $2$. Pairing each element of $G$ with
its inverse, we see that the elements of
$G$ sum to $u$. After we subtract the first entry of each column
from that column, rows $2$ and $3$ each list $G$ once, so their difference
has sum $u-u=0$. But this
difference also lists $G$ once, so its sum is $u\ne0$, a contradiction.
\end{proof}

\begin{corollary}\label{cor:dm}
Let $v\ge2$. A $(G,4,1)$-difference matrix with an adder exists for
some abelian group $G$ of order $v$ if and only if $v\ge4$ and
$v\not\equiv2\pmod4$.
\end{corollary}

\begin{proof}
If $v\equiv2\pmod4$, every abelian group of order $v$ has a unique
element of order $2$. So the conditions are necessary by
Lemma~\ref{lem:necessary}. For sufficiency, if $v$ is odd, the proof of
Theorem~\ref{thm:oa} gives the matrix. Otherwise, let $v=2^au$ with
$a\ge2$ and $u$ odd, and use Lemmas~\ref{lem:field}
and~\ref{lem:product}. If $u=1$, take $\F_{2^a}$. If $u\ge5$, take
$\F_{2^a}\times K$, where $K$ is a group of order $u$ from the odd case.
If $u=3$, then $v=12\cdot4^i$ or $v=24\cdot4^i$ with $i\ge0$, depending
on whether $a$ is even or odd. Start from the matrix of Ji and Yin over
$\Z_6\times\Z_2$ or $\Z_3\times\Z_2^3$ \cite[Lemmas~3.5 and 3.6]{JY10},
and apply Lemma~\ref{lem:product} $i$ times with the matrix over
$\F_4$.
\end{proof}

By a theorem of Ge \cite[Theorem~1.4]{Ge05}, these are also exactly
the orders $v$ for which a $(G,4,1)$-difference matrix exists for some
abelian group $G$ of order $v$.

\begin{table}[t]
\renewcommand{\arraystretch}{1.12}
\caption{Values for checking Example~\ref{ex:nine}.}\label{tab:nine}
\centering\small
\setlength{\tabcolsep}{3pt}
\begin{tabular}{@{}lccccc@{}}
\toprule
 & \multicolumn{3}{c}{at $P$, $\rho P$, $\rho^2P$, modulo $v$}
 & \multicolumn{2}{c}{at $P$, modulo $s$}\\
\cmidrule(lr){2-4}\cmidrule(l){5-6}
$P$ & $x_0$ & $z-x_0+x_1+x_2$ & $z+x_0-x_1-x_2$ & $z+x_0+x_1+x_2$ & $z-x_0-x_1-x_2$\\
\midrule
\multicolumn{6}{@{}l}{$v=27$, \ $s=9$}\\
$(0,1,-1;\,0)$    & $1$          & $7$          & $11$         & $0$ & $0$\\
$(2,3,10;\,8)$    & $2,3,10$     & $8,1,6$      & $3,8,4$      & $4$ & $2$\\
$(4,8,20;\,6)$    & $4,8,7$      & $3,4,11$     & $9,1,5$      & $2$ & $1$\\
$(6,22,12;\,8)$   & $6,5,12$     & $9,13,12$    & $7,6,10$     & $3$ & $4$\\
$(9,11,14;\,1)$   & $9,11,13$    & $10,5,2$     & $12,2,13$    & $1$ & $3$\\
\midrule
\multicolumn{6}{@{}l}{$v=45$, \ $s=15$}\\
$(0,1,-1;\,0)$    & $1$          & $13$         & $17$         & $0$ & $0$\\
$(17,18,11;\,2)$  & $17,18,11$   & $14,18,11$   & $10,7,8$     & $3$ & $1$\\
$(15,37,10;\,14)$ & $15,8,10$    & $1,17,4$     & $18,4,2$     & $1$ & $3$\\
$(12,26,14;\,14)$ & $12,19,14$   & $3,16,22$    & $14,16,20$   & $6$ & $7$\\
$(21,29,7;\,10)$  & $21,16,7$    & $20,21,7$    & $5,19,3$     & $7$ & $2$\\
$(22,9,25;\,0)$   & $22,9,20$    & $12,8,9$     & $12,22,21$   & $4$ & $4$\\
$(4,13,39;\,2)$   & $4,13,6$     & $5,2,10$     & $1,13,9$     & $2$ & $6$\\
$(2,3,5;\,0)$     & $2,3,5$      & $6,19,15$    & $6,11,15$    & $5$ & $5$\\
\bottomrule
\end{tabular}
\end{table}

\begin{corollary}\label{cor:cyclic}
Let $v\ge2$ with $9\nmid v$. A $(\Z_v,4,1)$-difference matrix with an
adder exists if and only if $v$ is odd and $v\ge5$.
\end{corollary}

\begin{proof}
A cyclic group of even order has a unique element of order $2$. So, by
Lemma~\ref{lem:necessary}, $v$ must be odd and at least $4$, hence at
least $5$. For sufficiency, if $\gcd(v,6)=1$, take the columns
$(0,t,2t,3t)^{\top}$ with adder entries $t$, for $t\in\Z_v$. Each
difference of two entries of the coefficient list $0,1,2,3$, or of the
list $0,1,3,4$ in $D^{\mathbf w}$, belongs to $\{\pm1,\pm2,\pm3,\pm4\}$,
and these are units in $\Z_v$. If $3\mid v$, then
$v=3s$ with $\gcd(s,6)=1$ and $s\ge5$, and Theorem~\ref{thm:dm}
applies.
\end{proof}

Corollary~\ref{cor:cyclic} leaves open the cyclic groups of order
divisible by $9$. For odd $v$ divisible by $9$, a
$(\Z_v,4,1)$-difference matrix exists if and only if $v>9$, by the
constructions of Ge \cite{Ge05} and of Zhang, Feng, and Wang
\cite{ZFW23} recalled in
Section~\ref{sec:prelim}. Some of these groups also admit an adder.

\begin{example}[$v=27$ and $v=45$]\label{ex:nine}
Let $s=v/3$, so that $s=9$ or $15$, and define $\rho$ and $\sigma$ as in
Section~\ref{sec:construction}. Let $\mathcal{P}$ be the set of
quadruples in the first column of Table~\ref{tab:nine}, put
$\mathcal{S}=\langle\sigma\rangle\mathcal{P}$ and
$\mathcal{L}=\langle\rho\rangle\mathcal{S}$, and define $\mathcal{H}$
as in Section~\ref{sec:construction}, with $C=(0,1,-1;\,0)$. Then
$\mathcal{L}$ is admissible, so by Lemma~\ref{lem:dictionary} it gives a
$(\Z_v,4,1)$-difference matrix with an adder.

To check this, we use the conventions of Section~\ref{sec:construction}
for absolute values. For each $P\ne C$ in $\mathcal{P}$,
Table~\ref{tab:nine} lists the absolute values modulo $v$ of $x_0$,
$z-x_0+x_1+x_2$, and $z+x_0-x_1-x_2$ at $P$, $\rho P$, and $\rho^2P$,
and for $C$ it lists these values at $\rho C$. Each of these three
columns consists of the numbers $1,2,\dots,(v-1)/2$, each once. So steps~(1)
and~(2) of the proof of Theorem~\ref{thm:dm} apply unchanged.
Step~(3) used $z\equiv0\pmod s$, which fails here. Instead,
Table~\ref{tab:nine} lists the absolute values modulo $s$ of
$z+x_0+x_1+x_2$ and $z-x_0-x_1-x_2$ at the quadruples in $\mathcal{P}$.
Each of these two columns consists of the numbers
$0,1,\dots,(s-1)/2$, each once. Since $\sigma$ negates both
expressions, the values of each of them on $\mathcal{S}$ represent
every residue modulo $s$. As in step~(3), adding $s$ and $2s$
under $\rho$ shows that each takes every value on $\mathcal{L}$.
\end{example}

If $\Z_a$ and $\Z_b$ admit four-row difference matrices with
adders, then so does $\Z_{ab}$, by Lemma~\ref{lem:product} applied to
its subgroup of order $b$. Let $v>9$ be odd and divisible by $9$, and
write $v=3^eu$ with $e\ge2$ and $3\nmid u$. If $e=2$, then $v=45$,
$v=9p$ for a prime $p\ge7$, or $v=(3a)(3b)$ with $a,b\ge5$ coprime to
$6$. If $e\ge3$, then $v=27^i\cdot3^ru$ with $i\ge0$ and
$r\in\{3,4,5\}$. Hence, by Theorem~\ref{thm:dm},
Corollary~\ref{cor:cyclic}, and Example~\ref{ex:nine}, a
$(\Z_v,4,1)$-difference matrix with an adder exists for every such $v$
if it exists for $v=81$, $v=243$, and $v=9p$ with $p\ge7$ prime.

\begin{problem}\label{prob:nine}
Does a $(\Z_v,4,1)$-difference matrix with an adder exist for every
odd $v>9$ divisible by $9$, or equivalently, for $v=81$, $v=243$, and
$v=9p$ with $p\ge7$ prime?
\end{problem}

Finally, consider even orders. The array in Lemma~\ref{lem:array} is
an $\OA(3,6,v)$ whether or not $v$ is odd, so by
Corollary~\ref{cor:dm}, an $\OA(3,6,v)$ exists for every
$v\equiv0\pmod4$. For $v\equiv2\pmod4$, no abelian group $G$ of order
$v$ admits a $(G,4,1)$-difference matrix by Lemma~\ref{lem:necessary},
so the method of this paper does not apply. For these orders, the
existence of an $\OA(3,6,v)$ remains open in general. Li and Cao give
explicit infinite families of such orders
\cite[Theorem~1.6 and Remark~6.6]{LC26}.

\begin{problem}\label{prob:even}
For which $v\equiv2\pmod4$ does an $\OA(3,6,v)$ exist?
\end{problem}

\section*{Use of generative AI}

The computer searches for examples of difference matrices with adders
and the simplification of the proofs were assisted by Codex (OpenAI)
and Claude Code (Anthropic). The author takes full
responsibility for the content of the paper.

\end{document}